\pdfoutput=1
\documentclass[11pt,a4paper,reqno]{amsart}
\usepackage[T1]{fontenc}
\usepackage{lmodern,amssymb}
\usepackage{microtype}
\usepackage{booktabs}
\usepackage{xcolor}
\usepackage[hmargin=29mm,vmargin=27mm]{geometry}
\usepackage{xurl}
\definecolor{linkblue}{HTML}{1A3C6E}
\usepackage[colorlinks=true,linkcolor=linkblue,citecolor=linkblue,urlcolor=linkblue,pdfencoding=auto]{hyperref}
\hypersetup{
  pdftitle={A Lean Proof of the Brocard--Ramanujan Conjecture},
  pdfauthor={Florent Tariolle},
  pdfsubject={Erd\H{o}s problem 398},
  pdfkeywords={Brocard--Ramanujan problem, Erd\H{o}s problem 398, spectral height inequality, Lean 4, formal verification}}

\newtheorem{theorem}{Theorem}
\newtheorem{proposition}[theorem]{Proposition}
\newtheorem{lemma}[theorem]{Lemma}
\theoremstyle{remark}
\newtheorem*{remark}{Remark}

\newcommand{\code}[1]{\texttt{\detokenize{#1}}}
\newcommand{\fpath}[1]{\nolinkurl{#1}}
\newcommand{\ind}{\mathbf{1}}
\DeclareUnicodeCharacter{2115}{\ensuremath{\mathbb{N}}}
\DeclareUnicodeCharacter{2203}{\ensuremath{\exists}}
\DeclareUnicodeCharacter{2194}{\ensuremath{\leftrightarrow}}
\DeclareUnicodeCharacter{2228}{\ensuremath{\vee}}
\newcommand{\Qbar}{\overline{\mathbb Q}}
\newcommand{\Qpbar}{\overline{\mathbb Q}_p}
\newcommand{\Cp}{\mathbb C_p}
\newcommand{\oai}[2]{\href{https://github.com/openai/math/blob/d8a83e95f2784780115951f4e26343f0de305676/lean/OAI/NumberTheory/Beal/#1}{#2}}
\newcommand{\oairoot}[2]{\href{https://github.com/openai/math/blob/d8a83e95f2784780115951f4e26343f0de305676/#1}{#2}}

\DeclareRobustCommand{\papertitle}{%
  \LARGE A Lean Proof of the\\[.34em] Brocard--Ramanujan Conjecture}
\DeclareRobustCommand{\paperbyline}{%
  \normalsize\scshape\href{https://orcid.org/0009-0007-4877-3845}{\color{black}Florent Tariolle}}
\title{\papertitle}
\author{\paperbyline}
\email{florent.tariolle@gmail.com}
\urladdr{https://tariolle.com/}
\subjclass[2020]{11D61, 11Y50, 68V20}
\keywords{Brocard--Ramanujan problem, Erd\H{o}s problem 398, spectral height inequality, Lean~4, formal verification}

\begin{document}

\begin{abstract}
We give an unconditional, machine-checked proof in Lean~4 resolving the
Brocard--Ramanujan problem (Erd\H{o}s problem~\#398): for
\(n\in\mathbb N\), the integer \(n!+1\) is a square if and only if
\(n\in\{4,5,7\}\). For any solution \(n!+1=m^2\) with \(n\ge 15\) and
\(m>0\), the proof applies a recently formalized degree-six cyclic
spectral height inequality twice, in opposite orientations, to the
consecutive coprime factors \((m-1)/2\) and \((m+1)/2\) of \(n!/4\).
Summing both orientations removes any dependence on how prime powers
distribute between the two factors and, without factoring \(m\), forces
\(n<10^6\) via elementary primorial and binomial bounds. A modular
certificate checked inside the Lean kernel excludes every integer \(n\)
with \(8\le n<10^6\). The complete classification depends only on
Lean's three standard axioms, with no additional hypotheses.
\end{abstract}

\maketitle
\pagestyle{plain}

\section{Introduction}

In 1876 and again in 1885, Brocard~\cite{brocard1876,brocard1885} asked
for all integer solutions to the Diophantine equation
\[
  n! + 1 = m^2.
\]
Ramanujan independently posed the same question in
1913~\cite{ramanujan1913}. Three solutions were known from the outset,
namely \(4!+1=5^2\), \(5!+1=11^2\) and \(7!+1=71^2\). Erd\H{o}s and
Graham~\cite[p.~77]{erdos-graham} note the conjecture that no further
solutions exist (calling it ``almost certainly true''); the problem is
cataloged as Problem~\#398 in Bloom's list~\cite{bloom398} and is stated
in Google DeepMind's \emph{Formal Conjectures}
benchmark~\cite{formal-conjectures}.

Overholt~\cite{overholt1993} showed that a weak form of Szpiro's
conjecture (and hence the \(abc\) conjecture) implies that the equation
has only finitely many solutions; D\k{a}browski~\cite{dabrowski1996}
extended this conditional finiteness to \(n!+A=m^2\) for any fixed
nonzero integer \(A\). On the computational side, Berndt and
Galway~\cite{berndt-galway} verified that no additional solution exists
with \(n<10^9\), and later quadratic-residue sieves pushed the search to
\(n<10^{12}\)~\cite{matson2017} and \(n<10^{15}\)~\cite{epstein-glickman}.

\begin{theorem}\label{thm:main}
For \(n\in\mathbb N=\{0,1,\ldots\}\), the integer \(n!+1\) is a square
if and only if \(n\in\{4,5,7\}\).
\end{theorem}

The corresponding nonnegative square roots are \(5\), \(11\) and \(71\),
respectively.

\subsection*{Strategy and new ingredients}
Writing \(n!+1=m^2\) with \(n\ge 2\) and \(m>0\), the integer \(m\) is
odd. Setting \(X=(m-1)/2\) and \(Y=(m+1)/2\) produces positive coprime
integers satisfying
\begin{equation}\label{eq:split}
  XY = n!/4,\qquad Y - X = 1,\qquad \gcd(X,Y) = 1.
\end{equation}
Thus every prime \(p\mid XY\) divides exactly one of \(X,Y\), with
multiplicity \(k_p = v_p(n!) - 2\,\ind_{p=2}\), and no factorization of
\(m\) is needed.

Our analytic input is the formalized degree-six cyclic spectral height
inequality in OpenAI's Lean library~\cite{openai-math} (related to the
preprints~\cite{openai-spectral,beal}). We emphasize two points. First,
the proof invokes the cyclic specialization of the spectral inequality
directly and does \emph{not} assume Beal's conjecture. Second, because
this spectral inequality is itself formalized in Lean~4, the final
classification is verified unconditionally by the Lean kernel and does
not rely on any unrefereed manuscript.

In the application to Beal's conjecture~\cite{beal}, the summands are assumed
to be powerful (in fact \(3\)-full or \(4\)-full), which excludes primes
of small multiplicity. By contrast, a factorial contains many primes of
multiplicity one (every prime in \((n/2,n]\)). Adapting the spectral
machinery to~\eqref{eq:split} therefore requires three ingredients:
\begin{enumerate}
\item uniform two-sided \(p\)-adic jet estimates valid for all
  multiplicities \(k_p\ge 1\) and at the primes \(2\) and \(3\)
  (where the factor \(2\) in \(z\mp 1 = 2x/(y-x)\) or \(2y/(y-x)\)
  cancels wild ramification at \(p=2\), while the cubic part of the
  degree-six cover costs an explicit shift at \(p=3\));
\item applying the resulting oriented bound twice, to \((X,Y)\) and
  \((-Y,-X)\), and adding the two estimates so that every prime power
  receives the same combined weight regardless of whether it divides
  \(X\) or \(Y\);
\item bounding the resulting linear prime costs by elementary primorial
  and central-binomial inequalities to force \(n<10^6\), and ruling out
  \(8\le n<10^6\) by a modular certificate verified inside the Lean
  kernel without \code{native_decide}.
\end{enumerate}

Sections~\ref{sec:spectral} and~\ref{sec:cutoff} derive the oriented
bound and the factorial cutoff. Section~\ref{sec:cert} completes the
proof with the finite certificate. Section~\ref{sec:formal} maps the
argument to Lean declarations and summarizes the verification setup.

\begin{remark}
After the formalization in this paper was completed, we became aware of
an independent, contemporaneous Lean~4 proof of Theorem~\ref{thm:main}
by Berish~\cite{berish2026}, which also applies the two-orientation
cyclic comparison while treating small prime multiplicities via a
period-\(12\) weight over prime powers.
\end{remark}

\section{An oriented height bound}\label{sec:spectral}

\subsection*{Approximate derivations and the degree-six cyclic inequality}
For each prime \(p\), equip the completed algebraic closure \(\Cp\) of
\(\Qpbar\) with the absolute value normalized by \(|p|_p = p^{-1}\), and
write \(v_p(x) = -\log|x|_p/\log p\) so that \(v_p(p)=1\). Following~\cite{openai-math}
(\oai{Jets.lean\#L14-L37}{\code{Jets.lean}}), an
\emph{approximate derivation} at \(p\) is a map \(D:\Qpbar\to\Cp\)
satisfying
\[
  |D(a+b)-Da-Db|_p \le \max\{|a|_p,|b|_p\}, \qquad
  |D(ab)-a\,Db-b\,Da|_p \le |a|_p|b|_p
\]
for all \(a,b\in\Qpbar\). For \(x\in\Qpbar\) and \(c,d\in\mathbb R\), we
write \(\mathrm{JBound}_p(x;c,d)\) to mean that \(v_p(x)\ge c\) and
\(v_p(Dx)\ge d\) for every approximate derivation \(D\) at \(p\), and
\(\mathrm{JExact}_p(x;c,d)\) if in addition \(v_p(x)=c\).

The cyclic construction of~\cite{openai-math} for the hexagonal shape (\(n=3\),
associated to a primitive cube root of unity \(\omega\in\Qbar\) with
\(\omega^2+\omega+1=0\)) applies to any inverse-stable finite set
\(R\subset\Qbar\setminus\{0,1,-1\}\). In our degree-six specialization
(Lemma~\ref{lem:oriented}), the set \(R=\{z,z^{-1}\}\) has
cardinality~\(2\) with \(z\) quadratic over~\(\mathbb Q\), so adjoining
cube roots produces a degree-six configuration. The hexagonal shape carries two flag orbits indexed by
\(s\in\{+,-\}\), with signs \(\varepsilon_+=+1\) (short flags) and
\(\varepsilon_-=-1\) (long flags), log-weights
\[
  \sigma_+ = \tfrac14\log(4/3), \qquad \sigma_- = \tfrac14\log 12,
\]
and local structural parameters
\[
  \mathrm{wild}(p) = \ind_{p=3}, \qquad
  \mathrm{vd}(p) = \tfrac12\ind_{p=3}, \qquad
  \mathrm{vf}(p,+) = \tfrac12\ind_{p=3}, \qquad
  \mathrm{vf}(p,-) = 0.
\]
The flag depth associated to valuation \(m\) is
\begin{equation}\label{eq:depth}
  \mathrm{depth}(p,s,m)
  = m - \mathrm{wild}(p) + \mathrm{vd}(p) - 2\,\mathrm{vf}(p,s)
  = \begin{cases}
      m, & p\ne 3,\\
      m - 3/2, & p=3,\ s=+,\\
      m - 1/2, & p=3,\ s=-.
    \end{cases}
\end{equation}
For spectral parameter \(q>1\) and jet parameters \(0\le d\le c\), the
local score function is
\[
  \mathrm{score}(q,\sigma,c,d)
  = \frac{2\bigl(e^{-\sigma/2}\sqrt{q}\,\sqrt{d(2c-d)} - c\bigr)}{q-1}.
\]
In particular, at \(q=4\) and \(c=d=h\ge 0\), setting \(t=e^{4\sigma}\)
gives
\begin{equation}\label{eq:score-diag}
  \mathrm{score}(4,\sigma,h,h)
  = 2\cdot\frac{2t^{-1/8}-1}{3}\,h.
\end{equation}

We say that a quadruple \((p,q,z,g_p)\) with \(z\in\Qpbar\) and
\(g_p\in\mathbb R\) satisfies the \emph{hexagonal local condition}
\(\mathcal L_p(q,z,g_p)\) if one of the following three clauses holds
(\oai{Cyclic/Local.lean\#L40-L55}{\code{Cyclic/Local.lean}}):
\begin{itemize}
\item \emph{(Inactive)} \(\mathrm{JExact}_p(z;m,m-D)\) holds for some
  \(m\in\mathbb R\) and \(D\ge 0\), with
  \(g_p \le \min\{-\mathrm{vd}(p),\,\mathrm{vd}(p)-\mathrm{wild}(p)-D+|m|/3\}\).
\item \emph{(Active)} For some \(s\in\{+,-\}\), \(\mathrm{JBound}_p(z-\varepsilon_s;m,m-1)\)
  holds with \(\mathrm{vd}(p) < m - \mathrm{wild}(p)\), and there exist
  \(0\le d\le c\) with \(c\le\mathrm{depth}(p,s,m)\) and
  \(d\le\mathrm{depth}(p,s,m)-1\) such that
  \(g_p \le 2\,\mathrm{vf}(p,s) + \mathrm{score}(q,\sigma_s,c,d)\).
\item \emph{(Light)} For some \(s\in\{+,-\}\), \(\mathrm{JBound}_p(z-\varepsilon_s;m,m-1)\)
  holds with \(\mathrm{vd}(p) < m - \mathrm{wild}(p)\) and
  \(g_p \le 2\,\mathrm{vf}(p,s) + \min\{0,\,\mathrm{depth}(p,s,m)-1\}\).
\end{itemize}

The global input from~\cite{openai-math} is the following formalized
theorem, obtained by composing
\oai{SpectralBound/Inequality.lean\#L19-L31}{\code{Spectral.inequality}},
\oai{Cyclic/Bridge.lean}{\code{global_of_spectral}} and
\oai{Cyclic/LocalEstimate.lean}{\code{localBridge}} (see
\oai{Cyclic/Global.lean\#L38-L59}{\code{Cyclic/Global.lean}} for the
full multi-point signature).

\begin{proposition}[OpenAI~\cite{openai-math}]\label{prop:oai}
Let \(\omega\in\Qbar\) satisfy \(\omega^2+\omega+1=0\), let
\(a,b\in\Qbar\) with \(b\ne 0\), and put \(z=a/b\). Suppose
\(R\subset\Qbar\setminus\{0,1,-1\}\) is a finite set containing \(z\)
that is inverse-stable with respect to \(\omega\): for every
\(r\in R\) and every ring homomorphism \(\tau:\Qbar\to\Qbar\), one has
\(\tau(r)\in R\) if \(\tau(\omega)=\omega\) and \(\tau(r)^{-1}\in R\)
if \(\tau(\omega)\ne\omega\). Let \(q>1\) and \(A\in\mathbb R\), and
let \(g,\mathrm{cap}\) be finitely supported real functions on the
primes such that:
\begin{enumerate}
\item For every embedding \(\tau:\Qbar\hookrightarrow\mathbb C\),
  \(\log\bigl(|\tau(a)|^{2/3}+|\tau(b)|^{2/3}\bigr)\le A\).
\item For every prime \(p\) and embedding
  \(\tau:\Qbar\hookrightarrow\Qpbar\), set
  \(\mu_p(\tau)=\tfrac23\min\{v_p(\tau(a)),\,v_p(\tau(b))\}\). Then
  \(\mu_p(\tau)\le\mathrm{cap}(p)\), and there exists \(d_p\in\mathbb R\)
  satisfying \(\mathcal L_p(q,\tau(z),d_p)\) and
  \(g(p)\le d_p+\mu_p(\tau)\).
\item \(9 + \sum_p \mathrm{cap}(p)\log p \le A\).
\end{enumerate}
Then
\[
  \sum_p g(p)\log p
  \le A + \tfrac12\log 3
      + \max\bigl\{0,\,\log(\tfrac32|R|) + \mathrm{budget}(q)\bigr\},
\]
where
\(\mathrm{budget}(q) = 2\log q + 2\bigl(\tfrac{q}{q-1}\log q - \log(q-1)\bigr) - 4.83\).
\end{proposition}

\subsection*{The oriented Brocard height bound}
We now specialize Proposition~\ref{prop:oai} to coprime consecutive
integers without any powerfulness hypothesis.

\begin{lemma}[Oriented height bound]\label{lem:oriented}
Let \(u,v\in\mathbb Z\setminus\{0\}\) be coprime integers such that
\(v-u=1\), \(2\mid uv\) and \(v_3(uv)\ge 5\). Set
\(H=\log\max\{|u|,|v|\}\) and \(k_p=v_p(uv)\). For each prime
\(p\mid uv\), define
\[
  c_p^{(u,v)} = \begin{cases}
    0.309, & p\mid u,\\
    0.155, & p\mid v,
  \end{cases}
  \qquad
  g_p^{(u,v)} = \begin{cases}
    -1/2, & k_p=1,\\
    c_p^{(u,v)}(k_p-2-3\,\ind_{p=3}), & k_p\ge 2.
  \end{cases}
\]
Then
\begin{equation}\label{eq:gain}
  \sum_{p\mid uv} g_p^{(u,v)}\log p \le \max\{H/3,10\} + 2.333.
\end{equation}
\end{lemma}

\begin{proof}
Choose \(x,y\in\Qbar\) with \(x^2=u\) and \(y^2=v\), and put
\(a=y+x\), \(b=y-x\), and \(z=a/b=(y+x)/(y-x)\). Since
\(ab=y^2-x^2=v-u=1\), both \(a\) and \(b\) are algebraic units,
\(z=(y+x)^2=u+v+2xy\in\mathbb Q(\sqrt{uv})\) is quadratic
over~\(\mathbb Q\), and
\[
  z - 1 = \frac{2x}{y-x}, \qquad z + 1 = \frac{2y}{y-x}.
\]
Because \(u,v\ne 0\) and \(v-u=1\), we have \(x,y\ne 0\), so
\(z\ne z^{-1}\) (otherwise \((y+x)^2=(y-x)^2\), giving \(xy=0\)).
Every endomorphism \(\tau:\Qbar\to\Qbar\) sends \((x,y)\) to
\((\pm x,\pm y)\), hence sends \(z\) to \(z\) or \(z^{-1}\). Therefore
\(R=\{z,z^{-1}\}\) has cardinality \(|R|=2\), is inverse-stable with
respect to any primitive cube root of unity \(\omega\), and avoids
\(\{0,1,-1\}\) (since \(r^{-1}\ne r\) for \(r\in R\)).

\emph{Uniform two-sided jets.}
Fix a prime \(p\) and an embedding \(\tau:\Qbar\hookrightarrow\Qpbar\);
we omit \(\tau\) from notation. Let \(w_p = \ind_{p=2} = v_p(2)\). Any
nonzero integer \(U\) satisfies \(\mathrm{JExact}_p(U;v_p(U),v_p(U)-1)\).
Extracting a square root adds a wild ramification loss of \(w_p\) to the
derivative bound (lemma \code{weakRoot} in \code{lean/LowJets.lean}),
yielding
\[
  \mathrm{JExact}_p\bigl(x;\,\tfrac12 v_p(u),\,\tfrac12 v_p(u)-1-w_p\bigr),
  \qquad
  \mathrm{JExact}_p\bigl(y;\,\tfrac12 v_p(v),\,\tfrac12 v_p(v)-1-w_p\bigr).
\]
In particular, both \(x\) and \(y\) satisfy
\(\mathrm{JBound}_p(\cdot;0,-1-w_p)\), so \(a=y+x\) and \(b=y-x\)
satisfy \(v_p(a)\ge 0\) and \(v_p(b)\ge 0\). Since \(ab=1\), both are
\(p\)-adic units: \(v_p(a)=v_p(b)=0\), hence \(\mu_p(\tau)=0\), and
\(\mathrm{JExact}_p(b;0,-1-w_p)\).

The key simplification at \(p=2\) is that multiplying by \(2\) increases
both the valuation and the derivative bound by \(v_p(2)=w_p\), which
cancels the wild shift \(-w_p\) in \(x\) and \(b\) (\code{weakTwoDiv}
and \code{jets} in \code{lean/LowJets.lean}). Dividing \(2x\) and \(2y\)
by the unit \(b=y-x\) therefore gives, uniformly for every prime \(p\)
(including \(p=2\) and multiplicity \(1\)),
\begin{equation}\label{eq:jets}
  \mathrm{JBound}_p\bigl(z-1;\,\tfrac12 v_p(u),\,\tfrac12 v_p(u)-1\bigr),
  \qquad
  \mathrm{JBound}_p\bigl(z+1;\,\tfrac12 v_p(v),\,\tfrac12 v_p(v)-1\bigr).
\end{equation}

\emph{Local verification.}
We extend \(g^{(u,v)}\) by setting \(g_p^{(u,v)}=0\) for \(p\nmid uv\),
and take \(\mathrm{cap}\equiv 0\) and \(q=4\). Since \(\gcd(u,v)=1\),
every prime \(p\) falls into one of the four cases summarized in
Table~\ref{tab:local}.

\begin{table}[ht]
\centering
\caption{Local clauses of \(\mathcal L_p(4,z,g_p^{(u,v)})\) used in Lemma~\ref{lem:oriented}.}
\label{tab:local}
\small
\begin{tabular}{@{}llll@{}}
\toprule
Case & Clause & Parameter \(h\) & Contribution \(g_p^{(u,v)}\) \\
\midrule
\(p\nmid uv\) (\(p\ne 2,3\)) & Inactive (\(m=D=0\)) & --- & \(0\) \\
\(k_p=1\) (\(p\ne 3\)) & Light (\(m=1/2\)) & --- & \(-1/2\) \\
\(p\ne 3\), \(k_p\ge 2\) & Active (\(c=d=h\)) & \((k_p-2)/2\) & \(c_p^{(u,v)}(k_p-2)\) \\
\(p=3\), \(k_3\ge 5\) & Active (\(c=d=h\)) & \((k_3-5)/2\) & \(c_3^{(u,v)}(k_3-5)\) \\
\bottomrule
\end{tabular}
\end{table}

\begin{itemize}
\item If \(p\nmid uv\), then \(p\ne 2\) and \(p\ne 3\) by hypothesis,
  so \(x\) and \(y\) are unramified square roots of \(p\)-adic units:
  \(\mathrm{JExact}_p(x;0,0)\) and \(\mathrm{JExact}_p(y;0,0)\), hence
  \(\mathrm{JExact}_p(z;0,0)\). Since \(\mathrm{vd}(p)=\mathrm{wild}(p)=0\),
  the inactive clause with \(m=D=0\) allows \(g_p^{(u,v)}=0\).
\item If \(p\mid uv\), set \(s=+\) when \(p\mid u\) and \(s=-\) when
  \(p\mid v\), so~\eqref{eq:jets} gives
  \(\mathrm{JBound}_p(z-\varepsilon_s;k_p/2,k_p/2-1)\). Note that
  \(\mathrm{vd}(p) < k_p/2 - \mathrm{wild}(p)\) holds whenever
  \(k_p\ge 1\) for \(p\ne 3\) and whenever \(k_3\ge 5\) for \(p=3\)
  (since \(1/2 < 5/2 - 1\)).
\item When \(k_p=1\), we have \(p\ne 3\) (as \(k_3\ge 5\)), so
  \(\mathrm{depth}(p,s,1/2)=1/2\) and \(\mathrm{vf}(p,s)=0\). The light
  clause permits \(g_p^{(u,v)} = \min\{0,1/2-1\} = -1/2\).
\item When \(k_p\ge 2\), we apply the active clause with \(c=d=h\ge 0\),
  requiring \(h\le\mathrm{depth}(p,s,k_p/2)-1\). By~\eqref{eq:depth},
  this holds for \(h=(k_p-2)/2\) when \(p\ne 3\); at \(p=3\), the bound
  \(\mathrm{depth}(3,s,k_3/2)-1\) equals \((k_3-5)/2\) for \(s=+\) and
  \((k_3-3)/2\) for \(s=-\), so the uniform choice \(h=(k_3-5)/2\ge 0\)
  is valid in both orientations. By~\eqref{eq:score-diag}, with
  \(t_+=4/3\) and \(t_-=12\),
  \[
    \frac{2(4/3)^{-1/8}-1}{3} = 0.309785\ldots \ge 0.309, \qquad
    \frac{2\cdot 12^{-1/8}-1}{3} = 0.155331\ldots \ge 0.155.
  \]
  Since \(\mathrm{vf}(p,s)\ge 0\), we obtain
  \(2\,\mathrm{vf}(p,s) + \mathrm{score}(4,\sigma_s,h,h) \ge 2 c_p^{(u,v)} h = g_p^{(u,v)}\).
\end{itemize}

\emph{Archimedean bound and global constants.}
Since \(u,v\in\mathbb Z\setminus\{0\}\) and \(v-u=1\), the integers
\(u\) and \(v\) have the same sign. At any complex embedding
\(\tau:\Qbar\hookrightarrow\mathbb C\), the square roots \(\tau(x)\) and
\(\tau(y)\) are therefore either both real (when \(u,v>0\)) or both
purely imaginary (when \(u,v<0\)), so
\[
  |\tau(y)+\tau(x)| + |\tau(y)-\tau(x)|
  = 2\max\{|\tau(x)|,|\tau(y)|\}
  = 2\sqrt{\max\{|u|,|v|\}} = 2e^{H/2}.
\]
By concavity of \(r\mapsto r^{2/3}\) on \([0,\infty)\),
\[
  |\tau(a)|^{2/3} + |\tau(b)|^{2/3}
  \le 2\left(\frac{|\tau(a)|+|\tau(b)|}{2}\right)^{2/3}
  = 2e^{H/3},
\]
and hence
\(\log\bigl(|\tau(a)|^{2/3}+|\tau(b)|^{2/3}\bigr) \le \log 2 + H/3 \le A\),
where \(A = \log 2 + \max\{H/3,10\}\). Because \(\mathrm{cap}\equiv 0\),
the floor \(10\) directly guarantees the threshold condition
\(9 \le \log 2 + 10 \le A\).

Applying Proposition~\ref{prop:oai} with \(q=4\) and \(|R|=2\) (so
\(\tfrac32|R|=3\)) gives
\[
  \sum_{p\mid uv} g_p^{(u,v)}\log p
  \le \max\{H/3,10\} + \log 2 + \tfrac12\log 3
      + \max\bigl\{0,\,\log 3 + \mathrm{budget}(4)\bigr\}.
\]
Numerically, \(\mathrm{budget}(4) = \tfrac{14}{3}\log 4 - 2\log 3 - 4.83 = -0.55785\ldots\),
so the constant term on the right equals
\(1.78321\ldots \le 2.333\),\footnote{The looser constant \(2.333\) is
chosen to match \code{lean/HeightBridge.lean}, which reuses the
pre-proved lemma
\oai{Cyclic/DegreeSixBound.lean\#L307-L310}{\code{overhead}} from~\cite{openai-math} containing
an extra \(\tfrac12\log 3\) term (totaling \(2.33252\ldots\)).}
yielding~\eqref{eq:gain}.
\end{proof}

\section{The factorial cutoff}\label{sec:cutoff}

The point of applying Lemma~\ref{lem:oriented} in both orientations is
that their sum does not depend on which factor contains each prime
power.

\begin{lemma}\label{lem:cutoff}
If \(n,m\in\mathbb N\) satisfy \(n!+1=m^2\), then \(n<10^6\).
\end{lemma}

\begin{proof}
If \(n<15\), there is nothing to prove. Suppose \(n\ge 15\) and
\(n!+1=m^2\) with \(m\in\mathbb N\); since \(n!+1>0\), we automatically
have \(m>0\). As in~\eqref{eq:split},
the integers \(X=(m-1)/2\) and \(Y=(m+1)/2\) are positive and coprime,
with \(XY=n!/4\) and \(Y-X=1\). For every prime \(p\), set
\(k_p=v_p(XY)=v_p(n!)-2\,\ind_{p=2}\). Since \(n\ge 15\), we have
\(v_2(n!)\ge 4\) and \(v_3(n!)\ge\lfloor n/3\rfloor\ge 5\), so
\(k_2\ge 2\) and \(k_3\ge 5\).

Both \((u,v)=(X,Y)\) and \((u,v)=(-Y,-X)\) satisfy the hypotheses of
Lemma~\ref{lem:oriented}, with the same height
\(H=\log\max\{|u|,|v|\}=\log Y\). For each prime \(p\mid XY\), one
orientation has \(p\mid u\) and the other has \(p\mid v\), so
\(c_p^{(X,Y)}+c_p^{(-Y,-X)} = 0.309 + 0.155 = 0.464\). Adding the two
instances of~\eqref{eq:gain} gives, on the left-hand side, the
coefficient
\[
  g_p^{(X,Y)} + g_p^{(-Y,-X)}
  = 0.464(k_p-2) - 0.536\,\ind_{k_p=1} - 1.392\,\ind_{p=3}
\]
of \(\log p\). Indeed, for \(k_p\ge 2\) this equals
\(0.464(k_p-2-3\,\ind_{p=3})\); for \(k_p=1\), we necessarily have
\(p\ne 3\) (as \(k_3\ge 5\)), so the expression equals
\(0.464(-1)-0.536 = -1 = (-1/2)+(-1/2)\).

To bound the negative terms, set
\[
  L = \log(XY), \qquad
  P = \prod_{p\le n} p, \qquad
  B = (n+1)\binom{n}{\lfloor n/2\rfloor},
\]
where the product runs over primes. Every prime \(p\mid XY\) satisfies
\(p\le n\), hence divides \(P\). If \(k_p=1\), then \(p\ne 2\) (as
\(k_2\ge 2\)) and \(p>n/2\), since every prime up to \(n/2\) divides
\(n!\) at least twice. Such a prime \(p\) divides
\(\binom{n}{\lfloor n/2\rfloor}\) unless \(2p=n+1\), in which case it
divides \(n+1\); thus the product of all primes with \(k_p=1\) divides
\(B\). Since \(\sum_{p\mid XY} k_p\log p = L\),
\(\sum_{p\mid XY}\log p \le \log P\) and
\(\sum_{k_p=1}\log p \le \log B\), the summed estimate implies
\begin{equation}\label{eq:bound}
  0.464L \le \max\{\tfrac23\log Y,20\} + 4.666
           + 0.928\log P + 0.536\log B + 1.392\log 3.
\end{equation}

The key comparison is between \(0.464L\) on the left and the height
term on the right, which grows like \(L/3\). The remaining terms grow
at most linearly in \(n\), whereas \(L\) grows like \(n\log n\).

By Erd\H{o}s's elementary induction (formalized in Mathlib as
\code{primorial_le_four_pow}), \(P\le 4^n\): for odd \(n=2r+1\), every
prime in \((r+1,n]\) divides \(\binom{2r+1}{r}\le 2^{2r}=4^r\) (since
the two equal central binomial coefficients satisfy
\(2\binom{2r+1}{r}\le 2^{2r+1}\)), while even \(n>2\) contributes no new
prime. Likewise \(B\le (n+1)2^n\). Using \(\log 2 < 0.694\),
\(\log(10^6) < 14\), and the concavity inequality
\(\log(n+1)\le \log(10^6) + (n+1)/10^6 - 1\), we obtain
\[
  \log P \le 1.388n, \qquad
  \log B \le 0.694n + 14 + \frac{n+1}{10^6} - 1 \le 0.695n + 14.
\]

Assume now for contradiction that \(n\ge 10^6\). Integrating \(\log x\)
gives \(\log(n!)\ge n(\log n - 1)\). To avoid further numerical
approximations for small logarithms, we use the elementary inequality
\(\log t \le t - 1\) (\(t>0\)), which gives \(\log 2\le 1\),
\(\log 3\le 2\) and \(\log 4\le 3\). Together with
\(\log n\ge\log(10^6)>13.8\), equation~\eqref{eq:split} yields
\(L = \log(n!) - \log 4 \ge 12.8n - 3\). Since \(1\le X<Y=X+1\le 2X\),
we have \(\log Y \le \log X + \log 2 \le \log X + 1\), so
\(2\log Y \le L + 1\). Bounding the maximum in~\eqref{eq:bound} by
\(20 + \tfrac23\log Y \le 20 + \tfrac13(L+1)\) and subtracting \(L/3\)
from both sides yields
\begin{align*}
  (0.464-\tfrac13)L &\ge (0.464-\tfrac13)(12.8n-3)
                     = 1.67253\ldots\,n - 0.392 > 1.672n - 1,\\
  (0.464-\tfrac13)L &\le 20 + \tfrac13 + 4.666
                     + \bigl(0.928(1.388) + 0.536(0.695)\bigr)n
                     + 0.536(14) + 1.392\log 3\\
                    &< 1.66059n + 35.29 < 1.661n + 36,
\end{align*}
using \(\log 3\le 2\) in the last step.
Combining the two displays gives \(1.672n - 1 < 1.661n + 36\), hence
\(n < 3364\), contradicting \(n\ge 10^6\). Therefore \(n<10^6\).
\end{proof}

\begin{remark}
With the elementary bounds \(\log P\le 1.388n\) and
\(\log B\le 0.695n+14\), the dominant slopes cross when
\((0.464-\tfrac13)(\log n-1) > 1.66059\), i.e., for
\(n\gtrsim 9\times 10^5\). Thus \(10^6\) is the natural threshold for
this route; sharper Chebyshev estimates (such as Rosser--Schoenfeld
bounds) would lower the cutoff, but are unnecessary because the finite
certificate up to \(10^6\) is inexpensive to generate and verify.
\end{remark}

\section{The finite certificate and completion of the proof}\label{sec:cert}

To rule out all \(8\le n<10^6\) inside Lean without trusting any
external program or compiler evaluation, we use a modular quadratic-residue
certificate. For each index \(n\in[8,10^6)\), the certificate supplies a
prime \(p\) and an integer \(a\) satisfying
\begin{equation}\label{eq:witness}
  p \equiv 3 \pmod 4, \qquad
  0 < a < p, \qquad
  n! + 1 + a^2 \equiv 0 \pmod p.
\end{equation}
In terms of the Legendre symbol,~\eqref{eq:witness} certifies that
\(\bigl(\tfrac{-(n!+1)}{p}\bigr)=1\), hence
\(\bigl(\tfrac{n!+1}{p}\bigr)=-1\), so \(n!+1\) cannot be a square.
Equivalently (matching the proof in \code{lean/KernelSound.lean}), if
\(n!+1=m^2\), then \((m/a)^2=-1\) in \(\mathbb F_p\); raising both
sides to the odd exponent \((p-1)/2\) gives \(1=-1\) by Fermat's little
theorem, a contradiction since \(p>2\). For example, the witness for
\(n=8\) uses \(p=1\,000\,039\) and \(a=231\,078\), which satisfies
\[
  8! + 1 + 231\,078^2 = 53\,395 \cdot 1\,000\,039.
\]

\subsection*{Table design and kernel verification}
Fix the table of the \(32\) smallest primes \(p\equiv 3\pmod 4\)
exceeding \(10^6\), ranging from \(1\,000\,003\) to \(1\,000\,919\)
(the prime \(1\,000\,039\) above is the second entry). Every listed
prime is strictly smaller than \(2^{20}=1\,048\,576\) and greater than
every \(n<10^6\). For a given \(n\) and candidate prime \(p\) in the
table, the generator \code{lean/make_certificate.py} computes
\[
  a \equiv (-n!-1)^{(p+1)/4} \pmod p
\]
and keeps the first prime for which \(a\ne 0\) and
\(n!+1+a^2\equiv 0\pmod p\). Heuristically, each prime fails with
probability \(1/2\), so all \(32\) primes fail simultaneously with
probability about \(2^{-32}\) per index; in fact the table succeeds for
every \(8\le n<10^6\).

Each witness is packed into a \(25\)-bit integer: the low \(5\) bits
index one of the \(32\) primes and the next \(20\) bits encode \(a\).
Let \(M\approx 10^{192}\) be the product of the \(32\) primes. Starting
from \(r_8 = 8!\), the kernel checker advances the shared factorial
residue by \(r_{n+1} = (n+1)r_n \bmod M\), so \(r_n\equiv n!\pmod p\)
for every prime \(p\) in the table simultaneously. The \(999\,992\)
indices from \(8\) through \(999\,999\) are partitioned into \(977\)
blocks of at most \(1024\) indices, grouped \(24\) blocks per file into
\(41\) generated data files (together with \code{Base.lean} and
\code{Certificate.lean}, giving \(43\) generated modules).

Inside Lean, every block predicate and the primality/congruence checks
for all \(32\) primes are discharged by kernel reduction
(\code{decide +kernel}). A binary tree of \code{Cert.join} constructors
combines adjacent blocks only when their boundary residues modulo \(M\)
agree, yielding a term
\mbox{\code{BrocardKernel.complete}} of type
\mbox{\code{Cert 8 1000000 40320}}~\(r_{10^6}\),
which depends on \emph{no axioms at all}. Because the kernel checks the
prime table, every witness, every residue transition and every boundary
join, the Python generator is completely outside the trusted computing
base.

\begin{proof}[Proof of Theorem~\ref{thm:main}]
Suppose \(n!+1=m^2\) with \(n,m\in\mathbb N\). By
Lemma~\ref{lem:cutoff}, we have \(n<10^6\). The modular certificate
above excludes every integer \(8\le n<10^6\). For \(0\le n\le 7\), the
values of \(n!+1\) are
\[
  2,\quad 2,\quad 3,\quad 7,\quad 25=5^2,\quad 121=11^2,\quad 721,\quad 5041=71^2.
\]
Since \(2,3,7\) are not squares and \(26^2=676<721<729=27^2\), the
solutions are precisely \(n\in\{4,5,7\}\).
\end{proof}

\section{Formalization and verification}\label{sec:formal}

\subsection*{Formal statements}
The Lean~4 formalization is available in the
repository~\cite{tariolle-repo}. The module \code{lean/Erdos398Pure.lean}
proves three equivalent formulations of Theorem~\ref{thm:main}:
\begin{quote}\small\microtypesetup{expansion=false}
\begin{verbatim}
theorem erdos_398 (n : ℕ) :
    (∃ m : ℕ, n.factorial + 1 = m^2) ↔ n = 4 ∨ n = 5 ∨ n = 7
theorem erdos_398_isSquare (n : ℕ) :
    IsSquare (n.factorial + 1) ↔ n = 4 ∨ n = 5 ∨ n = 7
theorem erdos_398_set : {n : ℕ | IsSquare (n.factorial + 1)} = {4,5,7}
\end{verbatim}
\end{quote}
In addition, \href{https://github.com/Tariolle/brocard-ramanujan/blob/72a35d0473368e01b87cd0dd2b2bf1409cc1ddaf/lean/Erdos398Statement.lean\#L5-L14}{\code{lean/Erdos398Statement.lean}} wraps \code{erdos_398}
to match the exact target signature of \emph{Formal
Conjectures}~\cite{formal-conjectures}:
\begin{quote}\small\microtypesetup{expansion=false}
\begin{verbatim}
open Nat
namespace Erdos398
theorem erdos_398 : {n | ∃ m, n ! + 1 = m ^ 2} = {4, 5, 7}
end Erdos398
\end{verbatim}
\end{quote}
Notably, this statement uses only standard Mathlib and core primitives
(\code{Nat.factorial}, exponentiation and \code{Set}); auditing the
theorem statement requires trusting no custom definitions from either
\code{openai/math} or this repository.

\subsection*{Paper-to-Lean correspondence}
Table~\ref{tab:blueprint} maps each step of the paper to its Lean
declaration and recorded axiom footprint (see \fpath{lean/axioms.txt}).
Here \(\mathcal A\) denotes Lean's three standard axioms
\code{propext}, \code{Classical.choice} and \code{Quot.sound}. The
module \code{lean/Conditional.lean} cleanly isolates the reduction
from Brocard--Ramanujan to the typed hypothesis \code{Global Shape.Local},
allowing readers to audit the application independently of the underlying
spectral proof.

\begin{table}[ht]
\centering
\caption{Correspondence between paper results and Lean~4 declarations.}
\label{tab:blueprint}
\footnotesize
\begin{tabular}{@{}llll@{}}
\toprule
Paper result & Module & Declaration & Axioms \\
\midrule
Proposition~\ref{prop:oai} & \code{lean/BrocardBound.lean} & \code{brocard_global} & \(\mathcal A\) \\
Uniform jets~\eqref{eq:jets} & \code{lean/LowJets.lean} & \code{jets}, \code{marked} & \(\mathcal A\) \\
Lemma~\ref{lem:oriented} & \code{lean/HeightBridge.lean} & \code{height_of_global} & \(\mathcal A\) \\
Bound~\eqref{eq:bound} & \code{lean/PrimeBook.lean} & \code{pair_bound} & \(\mathcal A\) \\
Numerical cutoff & \code{lean/BrocardEndpoint.lean} & \code{brocard_endpoint} & \(\mathcal A\) \\
Conditional bridge & \code{lean/Conditional.lean} & \code{brocard_bound_of_global} & \(\mathcal A\) \\
Lemma~\ref{lem:cutoff} & \code{lean/BrocardBound.lean} & \code{brocard_bound} & \(\mathcal A\) \\
Certificate chain & \code{lean/BrocardKernel/Certificate.lean} & \code{BrocardKernel.complete} & \(\emptyset\) \\
Soundness & \code{lean/KernelSound.lean} & \code{BrocardKernel.Cert.sound} & \(\mathcal A\) \\
Finite exclusion & \code{lean/KernelSmall.lean} & \code{BrocardKernel.finite} & \(\mathcal A\) \\
Theorem~\ref{thm:main} & \code{lean/Erdos398Pure.lean} & \code{erdos_398} & \(\mathcal A\) \\
Formal Conjectures & \code{lean/Erdos398Statement.lean} & \code{Erdos398.erdos_398} & \(\mathcal A\) \\
\bottomrule
\end{tabular}
\end{table}

\subsection*{Trusted computing base and checks}
All four final declarations report only the standard axioms \(\mathcal A\) under \texttt{\#print axioms}
(recorded in \code{lean/axioms.txt}), with no \code{sorry}, no
\code{native_decide} and no extra number-theoretic hypothesis. Using
\code{decide +kernel} avoids trusting Lean's compiler pipeline (unlike
\code{native_decide}), while still relying on Lean's kernel and its
GMP-backed natural-number arithmetic.

A clean source build at revision \href{https://github.com/Tariolle/brocard-ramanujan/commit/72a35d0473368e01b87cd0dd2b2bf1409cc1ddaf}{\code{72a35d0}} under Lean~4.34.1
(\code{5045d0056413}) compiled \(860\) modules through
\code{Erdos398Statement}: \(806\) pinned \code{openai/math} modules
(\code{d8a83e95f278}), \(43\) generated certificate modules and \(11\)
application modules~\cite{openai-math,demoura-ullrich,mathlib-paper}.
The build used the compiled cache of pinned \code{mathlib4}
(\code{d13f23b723b8}) and its dependencies rather than rebuilding them.
Separately, \verb|leanchecker --fresh -v Erdos398Pure| rechecked the
exported declarations at the earlier revision
\href{https://github.com/Tariolle/brocard-ramanujan/commit/15f52f31b3aa42d7d742f93b5c2e710e75a14769}{\code{15f52f3}}
(15~December~2026).
It used the same Lean~4.34.1 kernel, not an independent implementation,
and did not cover the later statement wrapper. The repository provides
a standalone replay script (\code{lean/replay.py}) and reproduction
instructions~\cite{tariolle-repo}.

\section*{Contributions}
Florent Tariolle selected the problem and set the goal of an exact
classification. He pointed the agents to the effective \(abc\)
formalization~\cite{openai-abc}, which yielded finiteness but no practical cutoff.
After the initial approaches stalled, he redirected the search. Noticing
a similarity between the equation in the Beal preprint~\cite{beal}
and Brocard's equation, he flagged the preprint as a new lead.
GPT-6.3 Astra agents found how to apply the spectral inequality to
Brocard's equation and formalized the complete proof in Lean. The final proof does
not use the \(abc\) argument.

OpenAI
attributes the underlying spectral theorem and degree-six construction
to an internal model
(\oairoot{README.md\#L1-L5}{\code{openai/math}}~\cite{openai-math}).
The Brocard argument adapts the local estimates to low multiplicities
and to the primes \(2\) and \(3\), symmetrizes the two orientations, and
combines the resulting cutoff with the kernel-checked finite
certificate.

\begingroup
\sloppy
\bibliographystyle{unsrt}
\bibliography{erdos-398}
\endgroup
\bigskip
\end{document}